\documentclass[11pt,letterpaper]{amsart}

\usepackage[utf8]{inputenc}
\usepackage{color}
\usepackage{amsfonts}
\usepackage{mathrsfs}
\usepackage{amsthm}
\usepackage{amssymb}
\usepackage[all]{xy}
\usepackage{extarrows}
\usepackage{bbding}
\usepackage{slashed}
\usepackage{xcolor}
\usepackage{dsfont}
\usepackage{tikz-cd} 
\usepackage[colorlinks, linkcolor=blue, citecolor=blue, urlcolor=blue]{hyperref}

\title[Threefold without Algebraic Approximation]{A Threefold in Fujiki class $\mathcal C$  That Admits no Algebraic Approximation}

\author{Zhiyuan Jiang}
\address{Department of Mathematics, Purdue University, West Lafayette, IN, USA}
\email{jian1206@purdue.edu}

\newcommand{\ses}[3]{0\longrightarrow #1\longrightarrow #2\longrightarrow #3\longrightarrow 0}

\newcommand{\set}[1]{\{#1\}}

\newcommand{\act}{\curvearrowright}

\newcommand{\defi}[1]{\textbf{#1}}

\newcommand{\spec}[1]{\operatorname{Spec}}

\newcommand{\op}[1]{\operatorname{#1}}
\newcommand{\cO}{\mathscr O}

\newcommand{\C}{\mathbb C}

\newcommand{\Z}{\mathbb Z}
\newcommand{\A}{\mathbb A}

\newcommand{\rH}{\operatorname{H}}
\newcommand{\rF}{\operatorname{F}}
\newcommand{\rR}{\operatorname{R}}
\newcommand{\rd}{\operatorname{d}}
\newcommand{\rT}{\operatorname{T}}

\newcommand{\Spec}{\operatorname{Spec}}

\newcommand{\Def}{\operatorname{Def}}

\newtheorem{thm}{Theorem}
\newtheorem{prop}{Proposition}
\newtheorem{lem}{Lemma}

\newtheorem{exm}{Example}
\newtheorem{df}{Definition}

\newtheorem{remark}{Remark}
\newtheorem{conjecture}{Conjecture}

\newcommand{\p}{\partial}

\newcommand{\dt}{\Delta}

\begin{document}

\begin{abstract}
We study a class of $3$-dimensional analytic varieties  in Fujiki's class $\mathcal C$ that admit no algebraic approximation, which shows that the Fujiki class $\mathcal C$ version of Kodaira's problem does not extend to slc threefolds. The example comes from   a pinching construction, and we prove that it admits no algebraic approximation by explicitly constructing its Kuranishi family. We also prove that the equivariant deformation problem of a compact K\"ahler manifold  with a trivial canonical bundle  equipped with an automorphism   is unobstructed.
\end{abstract}

\maketitle

\tableofcontents

\section{Introduction}

One central theme in complex geometry is to understand how projective varieties sit inside the world of K\"ahler varieties.

Recall that an algebraic approximation of a complex manifold $X$ is a (proper flat) deformation of $X$ such that algebraic fibers are dense near the central fiber. To understand the connection between K\"ahler varieties and projective varieties, Kodaira studied the following:

\begin{conjecture}[Kodaira's Problem; see {\cite[Problem 3.9]{MR1748602}}]
    Every compact K\"ahler manifold admits an algebraic approximation.
\end{conjecture}

Kodaira \cite{MR184257} proved the conjecture for K\"ahler surfaces. However, in every dimension at least $4$, Voisin \cite{MR2076925} constructed K\"ahler manifolds that admit no algebraic approximation.   In \cite{MR4176080}, Graf and Schwald constructed uniruled K\"ahler spaces  without algebraic approximations in higher dimensions. 
In dimension 3, Lin \cite{lin2024algebraicapproximationscompactkahler} answered Kodaira's problem affirmatively. Lin \cite{MR4149508} also proved  that algebraic approximations exist for K\"ahler manifolds of dimension $n$ and algebraic dimension $a(X) = n-1$. In \cite{oguiso2005bimeromorphicautomorphismgroupsnonprojective}, using rigid K3 automorphism pairs, Oguiso also constructed  counterexamples to Kodaira's problem in dimension at least $4$.

Since many  known examples are constructed using blow-ups,  it is  natural to expect that the minimal version of Kodaira's problem, known as Peternell's conjecture, holds.

\begin{conjecture}[Peternell; see {\cite[1.2]{MR3788856}}]
    Let $X$ be a normal compact $\mathbb Q$-factorial K\"ahler variety with terminal singularities and a nef canonical divisor. Then, $X$ admits an algebraic approximation.
\end{conjecture}

 In principle,
together with the MMP for K\"ahler manifolds, Peternell's conjecture would provide us with a way to study the bimeromorphic geometry of K\"ahler manifolds using projective approximations.

In  moduli theory in birational geometry, deformation theory arises naturally when one wants to understand the local structure of the moduli space near the boundary. However, in higher dimensions, degenerations of K\"ahler manifolds can fail to be K\"ahler and can have normal crossing singularities. It is also worth noting that since K\"ahlerness is not a bimeromorphic invariant, Fujiki class $\mathcal C$ turns out to be a more natural choice of the ambient category when one wants to study the birational geometry of K\"ahler manifolds. These observations motivate us to extend Kodaira's and Peternell's problems to singular analytic varieties in Fujiki's class $\mathcal C$.

Recall that we say a compact analytic variety is in Fujiki class $\mathcal C$ if it is bimeromorphic to a compact K\"ahler manifold. Following \cite[Definition 1.2]{lin2024algebraicapproximationscompactkahler}, we can define algebraic approximations for analytic varieties in a more general sense:

\begin{df}
    An algebraic approximation of a compact complex variety is a proper flat deformation of it such that Moishezon fibers are dense near the central fiber.
\end{df}

Then,  it is natural to ask whether every compact variety in Fujiki class $\mathcal C$ with normal crossing singularities and a nef canonical bundle  admits an algebraic approximation.

In \cite{lin2024algebraicapproximationscompactkahler}, Lin shows that every compact complex threefold in Fujiki class $\mathcal C$ with at worst rational singularities admits an algebraic approximation.  

In this paper, we study this problem for   threefolds with normal crossing singularities. Our main theorem is the following.

\begin{thm}\label{main-A}
    There exists a compact analytic threefold $X$  in Fujiki class $\mathcal C$ with normal crossing singularities and a nef canonical bundle such that $X$ admits no algebraic approximation.
\end{thm}

Since our construction has a nef canonical bundle  and slc singularities, Theorem \ref{main-A}  shows that if one wants to extend  Kodaira's problem to varieties in Fujiki's class $\mathcal C$,  the assumption of terminal singularities in Peternell's original conjecture  cannot be extended to that of slc singularities.

Our construction also shows why no algebraic approximation exists: By Lin's theorem, the normalization $\tilde X$ of $X$ does admit an algebraic approximation. Thus, our theorem shows that one obstruction to having algebraic approximations  comes from the gluing behaviors of the conductor, which,  in our case, can be described by the equivariant deformation theory of the conductor variety.

To explain Theorem \ref{main-A}, we start with a pinching construction. Let $S$ be a K3 surface and let $\sigma$ be an automorphism. We define $X(\sigma)$ as the quotient  of $S\times \mathbb P^1$ obtained by identifying two copies of $S$ via the automorphism $\sigma$. This construction was  considered by Swapnajit Das in \cite{das2026abundancesemilogcanonical} to give a counterexample to the abundance conjecture for slc varieties in Fujiki's class $\mathcal C$.  A related smooth suspension construction was studied by Magnússon in \cite{Kaehler_auto}. 
We study the deformation theory of $X(\sigma)$. We establish a complete description of the deformations of $X(\sigma)$ in the following sense:

\begin{thm}\label{main-B}
    Let $S$ be a compact K\"ahler manifold with $\omega_S\cong \cO_S$ and $\rH^0(S,T_S) = 0$ and let $\sigma$ be an automorphism of $S$. Then, $\Def(X(\sigma)) \cong \Def(S,\sigma)\times \dt$ and the family
  $\pi:\mathscr X\to \Def(S,\sigma)\times \dt$ constructed in section 6 is a Kuranishi family of $X(\sigma)$.
\end{thm}

The isomorphism $\Def(X(\sigma)) \cong \Def(S,\sigma)\times \dt$ has a very clean explanation. There are 2 types of deformations of $X(\sigma)$: locally trivial deformations and a pinching deformation. The locally trivial deformations come from the deformations of the automorphism pair $(S,\sigma)$ which are parameterized by $\Def(S,\sigma)$, while the pinching deformation provides a 1-parameter family parametrized by the unit disc $\dt$. We construct these two deformations and show that these 2 types of deformations actually exhaust all possibilities.

We are expecting that, under suitable assumptions, the deformation theory of a more general class of pinched varieties also contains an equivariant part, a pinching part and possibly a  part coming from monodromies assembled in a conceptual way. The product description of the Kuranishi space discussed above could be  regarded as a toy model for the general deformation theory of singular varieties constructed by gluing.

When $S$ is a K3 surface and $\sigma$ is an automorphism of $S$ such that the action of $\sigma$ on $\rH^{2,0}(S)$ is of infinite order, Lemma \ref{rigidity} shows that $\Def(S,\sigma)$ is trivial. As a result, Theorem \ref{main-B} gives an example in dimension $3$ which implies Theorem \ref{main-A}.

To understand the locally trivial deformations of $X(\sigma)$, we first need  to understand the equivariant deformations of its conductor, which is isomorphic to a compact Calabi-Yau manifold $S$ equipped  with an automorphism $\sigma$. We say $(S,\sigma)$ is \defi{unobstructed}  if its Kuranishi space $\Def(S,\sigma)$ (see \S 4) is smooth. The Bogomolov-Tian-Todorov theorem (see \cite[\S 10.3.2]{MR2451566}) shows that the deformation problem of $S$ is unobstructed.
We prove that the equivariant deformation problem is also unobstructed:

\begin{thm}[Unobstructedness]
    Let $(X,\sigma)$ be an automorphism pair in which $X$ is a compact K\"ahler manifold with $\omega_X\cong \cO_X$. Then,  the Kuranishi space $\Def(X,\sigma)$ is smooth. 
\end{thm}

Our proof is based on the fact that the deformations of $X$ that admit  extensions of the automorphism $\sigma$ can be described by the fixed locus of the action induced by $\sigma$ on the absolute Kuranishi space $\Def(X)$ (see \cite[2.2]{MR3778995}).  We use the period map to explicitly describe this fixed locus and prove that it is smooth.  For the hyperk\"ahler case, see \cite{MR3542771}.

The paper is organized as follows.  We first discuss the deformation theory of automorphism pairs in Section 4 and prove the unobstructedness theorem. Then, in Section $5$, we study the pinching construction $X(\sigma)$ and prove several properties that will be used later. In Section 6, we assemble the pinching deformation and the deformation of the automorphism pair $(S,\sigma)$ into one deformation, and by calculating the Kodaira-Spencer map $\kappa:\rH^1(S,T_S)^\sigma\times \C\to \operatorname{Ext}^1(\Omega_{X(\sigma)},\cO_{X(\sigma)})$, we show that the constructed family is semiuniversal.

\section*{Acknowledgments}

I would like to thank Professor Takumi Murayama for his support throughout this project. The main idea of  studying the deformation theory of the pinching construction was suggested by Professor Murayama. He also pointed out to me  that the Kuranishi construction could be used  to study Kodaira's problem. I am particularly grateful to him for patiently reading the manuscript and providing detailed feedback on every part of this paper.

I would also like to thank Professor James M\textsuperscript cKernan for many  insightful discussions and for his generous support and encouragement over the years. I also want to thank Swapnajit Das for many  helpful conversations and for discussing the construction in his paper.

The author was partially supported by  the Simons Foundation.

\section{Preliminaries}

\subsection{Local Systems}

Let $X$ be a complex manifold and let $\mathbb V$ be a local system of $\C$-vector spaces on $X$. In this paper, we always assume  that manifolds are connected.

Given a continuous curve $\gamma: [0,1]\to X$, it induces a canonical identification $\gamma_*: \mathbb V_{\gamma(0)}\to \mathbb V_{\gamma(1)}$ that only depends on the homotopy class of the path $\gamma$.
In particular, if $(X,0)$ is simply connected, there is a canonical isomorphism $\mathbb V_0\to \mathbb V_x$ for each $x\in X$, induced by a path connecting $0$ and $x$.

Now, consider a proper smooth morphism $\pi:\mathscr X\to S$ of complex manifolds. For $s\in S$, we denote $\mathscr X_s = X_s$ as the fiber of $s$. Then, $\operatorname{R}^i\pi_*\C$ is a local system on $S$ such that 
\[
    (\operatorname{R}^i\pi_*\C)_s  = \rH^i(X_s,\C).
\]
When $S$ is simply connected, we have a natural parallel transport isomorphism
\[
    \mathscr T:\operatorname{R}^i\pi_*\C\to \rH^i(X_0,\C),
\]
where $\rH^i(X_0,\C)$ should be regarded as a constant sheaf.

This construction is  functorial in the following sense.
Let $\pi_X, \pi_Y$ be two proper smooth morphisms fitting into the following commutative diagram
\[
    \begin{tikzcd}
        \mathscr X\arrow{r}{F}\arrow{d}{\pi_X} & \mathscr Y\arrow{d}{\pi_Y} \\
        S\arrow{r}{f}  & T
    \end{tikzcd}
\]
Then, it induces a morphism of local systems
\begin{equation}\label{eq: local-system-functoriality}
    F^*: f^{-1}\operatorname{R}^i{\pi_Y}_*\C\to \operatorname{R}^i{\pi_X}_*\C.
\end{equation}

Furthermore, given a path $\gamma$ connecting $s_1,s_2\in S$, write $t_i = f(s_i)$. Then the following diagram
\[
    \begin{tikzcd}
        \rH^i(Y_{t_1},\C)\arrow{d}{(f\circ \gamma)_*}\arrow{r}{F^*_{s_1}} & \rH^i(X_{s_1},\C)\arrow{d}{\gamma_*}\\
        \rH^i(Y_{t_2},\C)\arrow{r}{F^*_{s_2}} & \rH^i(X_{s_2},\C)
    \end{tikzcd}
\]
is commutative.

\subsection{Period Maps}

We will discuss  period maps in this subsection. A standard reference is \cite{MR2451566}.

Let $X$ be a compact K\"ahler manifold. We define the \defi{Hodge filtration}  of $X$ as 
\[
    \op F^p\rH^k(X,\C) = \rH^{p,k-p}(X)\oplus\cdots\oplus \rH^{k,0}(X),
\]
and $b^{p,k}(X) := \dim \rF^p\rH^k(X,\C)$.

Let $\pi:\mathscr X\to S$ be a proper smooth morphism such that $S$ is contractible with an identification of the central fiber $i:X\to \mathscr X$. Shrinking $S$ if it is necessary, we can assume all fibers are K\"ahler. Then, the parallel transport induces an isomorphism between local systems
\[
    \mathscr T: \rR^k\pi_*\C\to \rH^k(X,\C),
\]
which gives the following identification
\[
    \mathscr T_s: \rH^k(X_s,\C)\xrightarrow{\sim} \rH^k(X,\C).
\]

The \defi{period map} is defined as
\[
    \mathscr P^{p,k}: S\to \mathbb G(b^{p,k},\rH^k(X,\C)), \quad s\mapsto \mathscr T_s(\rF^p\rH^{k}(X_s,\C)),
\]
where $\mathbb G(k,V)$ is the Grassmannian of $k$-subspaces in $V$.

\section{Deformation Theory}

\subsection{The Kuranishi Space} 

For general deformation theory, we will follow the discussions in  \cite{MR2247603}, \cite{MR4970948} and \cite{MR508121}.  We write $\dt_\epsilon = \op{Spec}(\C[\epsilon]/\epsilon^2)$ and $\mathbb A^n = \mathbb A^n_\C$ and $\A^n_\epsilon = \mathbb A^n\times \dt_\epsilon$.

Let $X$ be a compact complex space. A (marked) \defi{deformation of $X$} is a Cartesian diagram
\[
    \begin{tikzcd}
        X \arrow{r}{i}\arrow{d} & \mathscr X\arrow{d}{\pi}\\
        \ast\arrow{r} & (S,0)
    \end{tikzcd}
\]
where $\pi$ is a proper flat morphism of germs.  When we want to emphasize the marked isomorphism, we write $(\mathscr X,i)$ for the deformation. We say a deformation $\pi:\mathscr X\to S$ of $X$ is \defi{semiuniversal} if, for every deformation $\mathscr Y\to T$ of $X$, there exists a morphism $f:(T,0)\to (S,0)$ such that $f^*\mathscr X\cong \mathscr Y$ and the differential map $df_0: \rT_0 T\to \rT_0S$ is uniquely determined (see \cite[2.1.8]{MR4970948}).

We are interested in the following marked deformation functor
\[
    \mathscr D_{X}(T) = \set{\text{marked deformations of } X \text{ over }T}/\sim.
\]
Then, the functor $\mathscr D_X$ admits a semiuniversal  deformation $\mathscr X(X)\to \Def(X)$, called the Kuranishi family (see \cite{MR508121}). The analytic germ $\Def(X)$ is called the Kuranishi space of $X$, and we usually denote $0\in \Def(X)$ as the distinguished point.

Following \cite[C.4]{MR4970948},  there exists a \defi{cotangent complex} $L_{X}^\bullet\in \mathscr D^-(\op{Mod}(\cO_X))$. Then, we define the \defi{$i$-th cotangent cohomology}
\[
    \op T_X^i = \op{Ext}^i_{\cO_X}(L_{X}^\bullet,\cO_X)
\]
and the \defi{$i$-th cotangent cohomology sheaf}
\[
    \mathscr T^i_X = \mathscr {E}xt^i_{\cO_X}(L_{X}^\bullet,\cO_X).
\]
In particular, the tangent sheaf is the $0$-th cotangent cohomology $T_X = \op{Hom}_{\cO_X}(\Omega_X,\cO_X) = \mathscr T^0_X$ (see \cite[Theorem C.4.8(2)]{MR4970948}).

We also have the following identification of the tangent space
\[
    \rT_0\Def(X)\cong  T_X^1.
\]

Given a deformation $\mathscr X\to S$, we will denote the \defi{Kodaira-Spencer} map by
\[
    \kappa: T_0S\to T^1_X.
\] 
 Let $X$ be a reduced lci compact complex variety. The KS map
can be explicitly given as follows (see \cite[\S 5]{MR508121}, \cite[1.1.10]{MR2247603}). There is a 1-1 correspondence between the set of isomorphism classes of 1st order deformations of $X$ and $T_X^1 = \op{Ext}^1(\Omega_X,\cO_X)$: For any 1st order deformation $\mathscr X_\epsilon\to \dt_\epsilon$ of $X$, it induces a short exact sequence
\begin{equation}\label{deformation-extension}
    0\to\cO_X\xrightarrow{1\mapsto d\epsilon}\Omega_{\mathscr X_\epsilon}|_X\to \Omega_X\to 0.
\end{equation}
This short exact sequence determines an extension of coherent sheaves, i.e. an element of $\op{Ext}^1(\Omega_X,\cO_X) = T^1_X$. This element represents the image of the KS map.

By \cite[Theorem 4.1]{MR508121}, the local-to-global spectral sequence 
    \[
        E^{p,q}_2 = \rH^p(X,\mathscr T_{X}^q)\Rightarrow T^{p+q}_{X}
    \]
    induces an exact sequence
\[
        0\to \rH^1(X,T_{X})\xrightarrow{i} T^1_{X}\xrightarrow{\gamma} \rH^0(X,\mathscr T_X^1).
\]

More explicitly, we have
\[
    0\to \rH^1(X,T_{X})\xrightarrow{i} \op{Ext}^1(\Omega_X,\cO_X)\xrightarrow{\gamma} \rH^0(X,\mathscr Ext^1(\Omega_X,\cO_X)).
\]

In this paper, we are mainly interested in the case when  $X$ is locally a hypersurface. The necessary calcuations are done in the following example.

\begin{exm}[Deformation of Hypersurfaces]\label{hypersurface-deformation}
    Let $X = \set{f(x_1,\dots,x_n) = 0}\subseteq \A^n$ be a reduced hypersurface. Then every 1st order deformation should be of the form
    \[
        \mathscr X_\epsilon = \set{f = \epsilon g}\subseteq \A^n_\epsilon \to \dt_\epsilon,
    \]
    where $\epsilon^2 = 0$ and $f,g\in \C[x_1,\dots,x_n]$.

    Then, we have the conormal exact sequence (see \cite[II.8.12]{gtm52})
    \begin{equation}\label{eq: hypersurface-conormal}
        0\to\cO_X\xrightarrow{1\mapsto df}\Omega_{\A^n}|_X\to \Omega_X\to 0,
    \end{equation}
    where left exactness comes from reducedness of $X$.

    Note that \eqref{eq: hypersurface-conormal} is  a free resolution of $\Omega_X$, and one can use it to calculate the $\op{Ext}^1(\Omega_X,\cO_X)$ functor (see \cite[III.6.5]{gtm52}). In fact, applying the functor $\op{Hom}(-,\cO_X)$, we obtain
    \begin{equation}\label{eq: ext-sequence}
        \op{Hom}(\Omega_{\A^n}|_X,\cO_X)\to \op{Hom}(\cO_X,\cO_X) \to \op{Ext}^1(\Omega_X,\cO_X)\to 0
    \end{equation}
    where, in terms of the dual basis in $\Omega_{\A^n}$, the first map is given  by
    \[
        (dx_i)^\vee\mapsto \frac{\p f}{\p x_i}.
    \]
    This implies that $T_X^{>1} = 0$ and
    \begin{equation}\label{eq: hypersurface-Ext}
        T_X^1 = \op{Ext}^1(\Omega_X,\cO_X) \cong \frac{\C[x_1,\dots,x_n]}{(f,\frac{\p f}{\p x_1},\dots, \frac{\p f}{\p x_n})},
    \end{equation}
    and similarly, we have $\mathscr T_X^{>1} = 0$ and
    \[
        \mathscr T_X^1 = \mathscr Ext^1(\Omega_X,\cO_X) \cong \frac{\cO_X}{(\frac{\p f}{\p x_1},\dots, \frac{\p f}{\p x_n})}.
    \]

    Next, we calculate the Kodaira-Spencer map. We start by comparing the free resolution \eqref{eq: hypersurface-conormal} with the standard sequence \eqref{deformation-extension} coming from the deformation:
    \[
        \begin{tikzcd}
            0\arrow{r} & \cO_X\arrow{d}{g}\arrow{r}{1\mapsto df} & \Omega_{\A^n}|_X\arrow{r}\arrow{d} & \Omega_X\arrow{d}{\cong}\arrow{r} & 0\\
            0\arrow{r} & \cO_X\arrow{r}{1\mapsto d\epsilon} & \Omega_{\mathscr X_\epsilon}|_X\arrow{r} & \Omega_X\arrow{r} & 0
        \end{tikzcd}
    \]
    Note that from $f = \epsilon g$, we obtain $df = gd\epsilon$ along the central fiber $X$. It follows that the first vertical map is the map of multiplication by $g$. 

    By \eqref{eq: ext-sequence}, the map $g:\cO_X\to \cO_X$ induces a class in $\operatorname{Ext}^1(\Omega_X,\cO_X)$. By  \cite[7.27]{MR2455920}, the class $g\in \operatorname{Ext}^1(\Omega_X,\cO_X)$ corresponds to the extension \eqref{deformation-extension}.
    In other words, we have the following explicit description of the KS map
    \[
        \kappa\biggl(\frac{d}{d\epsilon}\biggl) = g\in \frac{\C[x_1,\dots,x_n]}{(f,\frac{\p f}{\p x_1},\dots, \frac{\p f}{\p x_n})} \cong T_X^1.
    \]

    In particular, we have
    \[
        \gamma\circ\kappa\biggl(\frac{d}{d\epsilon}\biggl) = \gamma(g)\in \rH^0\biggl(X,\frac{\cO_X}{(\frac{\p f}{\p x_1},\dots, \frac{\p f}{\p x_n})}\biggl) \cong \rH^0(X,\mathscr T_X^1).
    \]

    Our calculations above are for  1st order deformations. Next, consider an actual deformation of $X$
    \[
        \mathscr X = \set{F(x_1,\dots,x_n,t) = 0}\subseteq \mathbb A^n\times S\to S.
    \]
    Then, every $v\in T_0S$ induces a 1st order deformation. By the discussion above, we have
    \[
        \kappa_\pi(v) = -v(F) \in \frac{\C[x_1,\dots,x_n]}{(f,\frac{\p f}{\p x_1},\dots, \frac{\p f}{\p x_n})} \cong T_X^1,
    \]
    where $\kappa_\pi$ is the KS map of the family $\pi$ and similarly
    \[
        \gamma\circ\kappa(v) = -v(F)\in \rH^0\biggl(X,\frac{\cO_X}{(\frac{\p f}{\p x_1},\dots, \frac{\p f}{\p x_n})}\biggl) \cong \rH^0(X,\mathscr T_X^1),
    \]
    where $v(F)$ is the directional derivative of $F$ along the direction $v$.

    The calculations above work for analytic germs of hypersurfaces if one replaces the polynomial ring $\C[x_1,\dots,x_n]$ by $\C\{x_1,\dots,x_n\}$.
\end{exm}

\subsection{Deformations of Calabi-Yau Manifolds}

Let $X$ be a compact K\"ahler manifold of dimension $n$ with $\omega_X \cong \cO_X$. We will apply the calculations in Section 2.

By the Bogomolov-Tian-Todorov theorem (see \cite[\S 10.3.2]{MR2451566}), the Kuranishi space $\Def(X)$ is smooth with tangent space $\rT_{0}\Def(X) = \rH^1(X,T_X)$ and the Kuranishi family 
\[
    \pi: \mathscr X\to \Def(X)
\]
is universal (See also \cite[3.5]{MR3867651}).

Since $\omega_X\cong \cO_X$, we have  that $\rH^{n,0}(X_t) \cong \C$ is a line sitting inside $\rH^n(X,\C)$. Thus, the period map
\[
        \mathscr P^{n,n}: \Def(X)\to \mathbb P(\rH^n(X,\C)), \quad \mathscr P^{n,n}(t) = \rH^{n,0}(X_t)
    \]
takes values in $\mathbb P(\rH^n(X,\C))$. Then,  \cite[10.12; \S 10.2.3]{MR2451566} shows that
\[
    \rd \mathscr P^{n,n}: \rH^1(X,T_X)\to \operatorname{Hom}(\rH^{n,0}(X),\rH^{n-1,1}(X))\subseteq \operatorname{Hom}\biggl(\rH^{n,0}(X),\frac{\rH^{n}(X,\C)}{\rH^{n,0}(X)}\biggl)
\]
is given by
\[
    \rd\mathscr P^{n,n}_0(u)\omega = u\lrcorner \omega.
\]

Since $\omega_X = \cO_X$, the contraction is an isomorphism and we obtain:

\begin{thm}\cite[10.27]{MR2451566}\label{CY-Torelli}
    Let $X$ be a compact K\"ahler manifold of dimension $n$ with $\omega_X \cong \cO_X$.  Then, 
    \[
        \rd \mathscr P^{n,n}_0: \rH^1(X,T_X)\to \operatorname{Hom}(\rH^{n,0}(X),\rH^{n-1,1}(X))
    \]
    is an isomorphism, and consequently, $\mathscr P^{n,n}$    
    is an immersion near $0$.
\end{thm}

Now, assume $\sigma:X\to X$ is an automorphism. Then, by universality of the Kuranishi family, there is a unique morphism  $\varphi_\sigma$ and a lift $\bar\sigma$ such that the diagram
\[
    \begin{tikzcd}
        \mathscr X\arrow{r}{\bar\sigma}\arrow{d}{\pi} & \mathscr X\arrow{d}{\pi}\\
        \operatorname{Def}(X)\arrow{r}{\varphi_\sigma} & \operatorname{Def}(X)
    \end{tikzcd}
\]
is Cartesian and that $\bar\sigma_0 = \sigma$. We would like to  calculate $\varphi_\sigma(t)$ using the period map $\mathscr P^{n,n}$.

In fact, for $t\in \Def(X)$, there is an isomorphism $\sigma_t:X_{t}\to X_{\varphi_\sigma(t)}$ which induces an isomorphism 
\[
    \sigma^*_t: \rH^n(X_{\varphi_\sigma(t)},\C)\to \rH^n(X_t,\C).
\]

Then, by \eqref{eq: local-system-functoriality}, we obtain a commutative diagram
\[
        \begin{tikzcd}
            \rH^n(X_{\varphi_\sigma(t)},\C)\arrow{r}{\bar\sigma_t^*}\arrow{d}{\mathscr T_{\varphi_\sigma(t)}} & \rH^n(X_{t},\C)\arrow{d}{\mathscr T_{t}}\\
            \rH^n(X,\C)\arrow{r}{\sigma^*} & \rH^n(X,\C)
        \end{tikzcd}
    \]

This implies that
\begin{equation}\label{eq: period-parallel-transport}
    \sigma^*[\mathscr P^{n,n}(\varphi_\sigma(t))] = \mathscr P^{n,n}(t),
\end{equation}
where $\mathscr P^{n,n}(\varphi_\sigma(t))$ and $\mathscr P^{n,n}(t)$ are regarded as subspaces of $\rH^n(X,\C)$ so that $\sigma^*$ moves subspaces in $\rH^n(X,\C)$.

\section{Equivariant Deformation Theory}

We will follow the theory developed in \cite{MR3778995}. See also \cite{MR3542771} for the discussion and calculations in the hyperk\"ahler case.

\begin{df}
    An \defi{automorphism pair}  is a pair $(X,\sigma)$ where $X$ is a compact complex manifold and $\sigma\in \op{Aut}(X)$ is an automorphism of $X$.
\end{df}

Let $(X,\sigma)$ be an automorphism pair. A deformation of an automorphism pair $(X,\sigma)$ is a marked deformation of $X$ together with a relative automorphism acting on the total space. We are interested in the deformation functor
\[ 
    \mathscr D_{X,\sigma}(T) = \set{\text{marked deformations of } (X,\sigma) \text{ over }T}/\sim.
\]

By \cite{MR521637}, the deformation problem $\mathscr D_{X,\sigma}$ admits a semiuniversal family $\mathscr X(X,\sigma)\to \Def(X,\sigma)$. By \cite[\S 3.1]{MR521637}, its tangent space is given by
\begin{equation}\label{eq: equivariant-tangent-space}
    \ses{\frac{\rH^0(X,T_X)}{A_\sigma}}{\rT_0\Def(X,\sigma)}{\rH^1(X,T_X)^\sigma},
\end{equation}
where $A_\sigma = \set{\sigma^nv-v: n\in \Z, v\in \rH^0(X,T_X)}$.

We will use the construction in \cite[\S 2.2]{MR3778995}, but under a slightly weaker assumption. We assume that $X$ is a compact complex manifold such that the Kuranishi family $\mathscr X\to \Def(X)$ is universal. This universality assumption is satisfied, for example, whenever $\rH^0(X,T_X) = 0$ (see \cite[2.1.1]{MR3778995}).

For an automorphism pair $(X,\sigma)$ and a (marked) deformation $\pi:\mathscr Y\to T$ of $X$ with the identification $i:X\to \mathscr Y_0$, we say $\sigma$ extends to an automorphism over $T$ if there is an isomorphism $\bar\sigma: \mathscr Y\to \mathscr Y$ such that $\pi\circ \bar\sigma = \pi$ and $\bar\sigma|_{\mathscr Y_0} = \sigma$. Alternatively, an extension of $\sigma$ is exactly a marked isomorphism $(\mathscr Y,i\circ \sigma^{-1})\to (\mathscr Y,i)$ over $T$. 

Then, we introduce the following auxiliary functor
\[
     {\mathscr D_X^\sigma}(T) = \set{\text{deformations of } X \text{ over }T \text{ such that }\sigma\text{ admits an extension}}/\sim.
\]

It follows from the definition that
there are natural transformations
\[
    \mathscr D_{X,\sigma} \twoheadrightarrow \mathscr D_X^\sigma \hookrightarrow \mathscr D_{X}.
\]

\begin{prop}
    Let $X$ be a compact  manifold such that the Kuranishi family 
    \[
        \pi: \mathscr X\to \Def(X)
    \]
    is universal, and let $\sigma$ be an automorphism of $X$. Then
    \begin{enumerate}
        \item There exists a unique automorphism $\varphi_\sigma$ of $\Def(X)$ such that there exists a commutative diagram
        \[
    \begin{tikzcd}
        \mathscr X\arrow{r}{\bar\sigma}\arrow{d}{\pi} & \mathscr X\arrow{d}{\pi}\\
        \operatorname{Def}(X)\arrow{r}{\varphi_\sigma} & \operatorname{Def}(X)
    \end{tikzcd}
    \]
    where $\bar\sigma$ is an automorphism of $\mathscr X$ with $\bar\sigma|_{\mathscr X_0} = \sigma$.

    \item The fixed subscheme $Z_\sigma = \Def(X)^{\varphi_\sigma}$ represents $\mathscr D_X^\sigma$. 
    \end{enumerate}
\end{prop}

\begin{proof}
    (1) Since both $\bar\sigma$ and $\varphi_\sigma$ are isomorphisms, the diagram is Cartesian. Since $\pi$ is universal, such a $\varphi_\sigma$ must be unique if it exists.
    
    Let $\mathscr X\to \Def(X)$ be the deformation with a different identification of the central fiber $i\circ \sigma^{-1}: X\to \mathscr X$.  Then, universality induces a morphism $\varphi_\sigma$. By applying the same argument to $\sigma^{-1}$, we conclude that $\varphi_\sigma$ admits an inverse $\varphi_{\sigma^{-1}}$ and hence $\varphi_\sigma$ is an automorphism.

    (2) Let $(\mathscr Y,j)\to T$ be a deformation of $X$ induced by $f:T\to \Def(X)$. Then 
    \[
        (\varphi_\sigma\circ f)^*(\mathscr X,i) \cong f^*(\mathscr X,i\circ \sigma^{-1}) \cong (\mathscr Y,j\circ \sigma^{-1}),
    \]
    which implies  that $(\mathscr Y,j\circ\sigma^{-1})$ is induced by $\varphi_\sigma\circ f$. Then, the universality of $\pi$ implies that 
    \[
        \sigma\ \text{extends to}\ T \iff (\mathscr Y,j\circ\sigma^{-1})\cong (\mathscr Y,j) \iff \varphi_\sigma\circ f = f,
    \]
    which is further equivalent to $f$ factoring through $\Def(X)^{\varphi_\sigma}$.
\end{proof}

Assume that $X$ admits no infinitesimal automorphisms, i.e. $\rH^0(X,T_X) = 0$.
Intuitively, the fixed subscheme $\operatorname{Def}(X)^{\varphi_\sigma} =: Z_\sigma$ should be the Kuranishi space of the pair $(X,\sigma)$, and indeed it is:

\begin{prop}
    Let $(X,\sigma)$ be an automorphism pair with $\rH^0(X,T_X) = 0$. Then, the  Kuranishi family of the automorphism pair $(X,\sigma)$
    \[
        \mathscr X(X,\sigma)\to \op{Def}(X,\sigma)
    \]
    exists, and it is isomorphic to 
    \[
        \mathscr X(X)\times_{\operatorname{Def}(X)} Z_\sigma\to Z_\sigma.
    \]
    Furthermore, the tangent space can be identified with the subspace of all $\sigma$-invariant classes in $\rH^1(X,T_X)$:
\[
    T_0\op{Def}(X,\sigma) = \rH^1(X,T_X)^\sigma.
\]
\end{prop}

\begin{proof}
    See \cite[Proposition 2.5]{MR3778995}.
\end{proof}

\begin{lem}\label{fixed-locus-smooth}
    Let $X$ be a compact K\"ahler manifold with $\omega_X \cong \cO_X$ and let $\sigma$ be an automorphism of $X$. The fixed germ $Z_\sigma = \Def(X)^{\varphi_\sigma}$ is smooth.
\end{lem}

\begin{proof}
    Using the notation introduced above, there is a commutative diagram
    \[
    \begin{tikzcd}
        \mathscr X\arrow{r}{\bar\sigma}\arrow{d}{\pi} & \mathscr X\arrow{d}{\pi}\\
        \operatorname{Def}(X)\arrow{r}{\varphi_\sigma} & \operatorname{Def}(X)
    \end{tikzcd}
    \]
    where we write $\mathscr X = \mathscr X(X)$ and $\mathscr P = \mathscr P^{n,n}$ for simplicity.
    
    Our strategy is to use the local Torelli theorem to study $\varphi_\sigma$ explicitly in $\mathbb P(\rH^n(X,\C))$.
     We consider the Hodge decomposition at the central fiber
    \[
        \rH^n(X,\C) = \rH^{n,0}(X)\oplus \rH^{n-1,1}(X)\oplus \rH^{\le n-2},
    \]
    where $\rH^{\le n-2} = \rH^{n-2,2}(X)\oplus \dots\oplus \rH^{0,n}(X)$.
    Then, using the function graph description, we can identify a neighborhood of $\mathscr P(0) = \rH^{n,0}(X)$ with the affine space
    \[
        \operatorname{Hom}(\rH^{n,0}(X), \rH^{n-1,1}(X)\oplus \rH^{\le n-2}).
    \]

    Fix $0\ne\omega\in \rH^0(X,\omega_X)$ and write $\sigma^*\omega =: \lambda \omega$. In these coordinates, we can write 
    \[
        \mathscr P(t) = [\omega + \eta(t) + \epsilon(t)]
    \]
    where $\eta(t)\in \rH^{n-1,1}(X)$ and $\epsilon(t)\in \rH^{\le n-2}$. Then,  the morphism between germs
    \[
        \eta: (\Def(X),0)\to (\rH^{n-1,1}(X),0)
    \]
    is an isomorphism, because $d\eta_0$ is an isomorphism by Theorem \ref{CY-Torelli}.

    By \eqref{eq: period-parallel-transport}, we have
    \[
        \sigma^*[\omega+\eta(\varphi_\sigma(t))+\epsilon(\varphi_\sigma(t))] = [\omega+\eta(t)+\epsilon(t)],
    \]
    which implies that
    \[
        \sigma^*\eta(\varphi_\sigma(t)) = \lambda\eta(t).
    \]
    This shows that $\eta\varphi_\sigma\eta^{-1} = \lambda(\sigma^*)^{-1}$ on the germ $\rH^{n-1,1}(X)$.
    As a result, we have an isomorphism $\Def(X)^{\varphi_\sigma} \cong \rH^{n-1,1}(X)_\lambda$, where $\rH^{n-1,1}(X)_\lambda$ is the $\lambda$-eigenspace. This implies that $Z_\sigma$ is smooth.
\end{proof}

To study the deformation of $(X,\sigma)$, which includes a specific choice of the lifting automorphism, we need to understand the automorphisms over $Z_\sigma$. 

\begin{prop}\label{group-scheme-smooth}
    Let $\mathscr X_{Z_\sigma}\to Z_\sigma$ be the pullback family. Then, 
    \begin{enumerate}
        \item The morphism $\operatorname{Aut}_{Z_\sigma}(\mathscr X_{Z_\sigma})\to Z_\sigma$ is well-defined and smooth at $\sigma$.  
        \item (Universal Property) For any $f: T\to Z_\sigma$, there is a bijection between the set of all lifts of $f$  to $\operatorname{Aut}_{Z_\sigma}(\mathscr X_{Z_\sigma})$ that send the distinguished point to $\sigma$ and the set of extensions of $\sigma$ to $f^*\mathscr X_{Z_\sigma}\to T$.
    \end{enumerate}
\end{prop}

\begin{proof}
    Since $\mathscr X_{Z_\sigma}\to Z_\sigma$ is a proper smooth morphism, we know, as a standard construction,
    \[
    \operatorname{Aut}_{Z_\sigma}(\mathscr X_{Z_\sigma}) =  \operatorname{Isom}_{Z_\sigma}(\mathscr X_{Z_\sigma},\mathscr X_{Z_\sigma})
    \]
    exists and satisfies the universal property.

    By \cite[Lemma 2.25]{lin2024algebraicapproximationscompactkahler}, translating by a section $\bar \sigma$ if needed, to show that $\operatorname{Aut}_{Z_\sigma}(\mathscr X_{Z_\sigma})\to Z_\sigma$ is smooth at $\sigma$, it suffices to show that  $t\mapsto h^0(X_{t},T_{X_t})$ is constant. In fact, since $\omega_{X_t}$ is trivial for $t$ near $0$, we have
    \[
        \rH^0(X_t,T_{X_t}) \cong \rH^0(X_t,\Omega_{X_t}^{n-1}) = \rH^{n-1,0}(X_t),
    \]
    which has constant dimension by deformation invariance of Hodge numbers.
\end{proof}

Recall that  a \defi{small extension} of a local Artinian $\C$-algebra $A$ with residue field $\C$ is a surjection $A'\to A$ from a local Artinian $\mathbb C$-algebra $A'$ such that the kernel $I$ is $1$-dimensional and  $I^2=0$ (see \cite[C.1.4]{MR4970948}).

\begin{thm}[Unobstructedness]\label{unobstruction}
    Let $(X,\sigma)$ be an automorphism pair where $X$ is a compact K\"ahler manifold with $\omega_X\cong \cO_X$. Then,  the Kuranishi space $\Def(X,\sigma)$ is smooth. 
\end{thm}

\begin{proof}
    Let $A'\to A$ be a small extension of local Artinian $\C$-algebras, and $\mathscr Y_A\to\operatorname{Spec}(A)$ be a deformation with a marked automorphism $\bar\sigma_A$.

    Since in particular the deformation $\mathscr Y_A\to \operatorname{Spec}(A)$ admits an extension of $\sigma$, there is a Cartesian diagram
    \[
        \begin{tikzcd}
            \mathscr Y_A\arrow{r}\arrow{d} & \mathscr X_{Z_\sigma}\arrow{d}\arrow{r} & \mathscr X\arrow{d}{\pi}\\
            \Spec A\arrow{r}{f_A} & Z_\sigma\arrow{r} & \Def(X)
        \end{tikzcd}
    \]
    By Lemma \ref{fixed-locus-smooth}, we have $Z_\sigma$ is smooth and hence  $f_A$ extends to some $f_{A'}: \Spec(A')\to Z_\sigma$. By Proposition \ref{group-scheme-smooth}, the extension $\bar\sigma_A$ corresponds to a lift $\psi_A: \Spec(A)\to \operatorname{Aut}_{Z_\sigma}(\mathscr X_{Z_\sigma})$ of $f_A$. By Proposition \ref{group-scheme-smooth}, we know $\operatorname{Aut}_{Z_\sigma}(\mathscr X_{Z_\sigma})\to Z_\sigma$ is smooth at $\sigma$, and hence $\psi_A$ extends to $\psi_{A'}:\Spec(A')\to \operatorname{Aut}_{Z_\sigma}(\mathscr X_{Z_\sigma})$, which gives an extension of $\bar\sigma_A$ to $\bar\sigma_{A'}$ on $\mathscr Y_{A'}\to \Spec(A')$. The unobstructed criterion implies that the deformation problem is unobstructed and hence $\Def(X,\sigma)$ is smooth.
\end{proof}

Next, we discuss a class of  K3 surfaces such that $(S,\sigma)$ is rigid, which will be  used later in our construction of varieties admitting no algebraic approximation. The following property is  discussed in the proofs \cite[3.3-3.6]{MR1896103} (See also \cite{oguiso2005bimeromorphicautomorphismgroupsnonprojective}). We state the formulation that we need for our purpose and prove it for completeness.

\begin{lem}\label{rigidity}
    Let $S$ be a K3 surface with an automorphism $\sigma\in \op{Aut}(S)$ whose action on $\rH^{2,0}(S)$ is of infinite order. Then, $\rH^1(S,T_S)^\sigma = 0$.
\end{lem}

\begin{proof}
    Fix a top form $\omega\in \rH^0(S,\omega_S)$. We can write $\sigma^*\omega = \lambda\omega$. Then, by using the contraction isomorphism, we can identify $\rH^1(S,T_S)^\sigma$ with the $\lambda$-eigenspace of $\rH^{1,1}(S)$, i.e.
    \[
        \rH^1(S,T_S)^\sigma = \set{\alpha\in \rH^{1,1}(S)|\sigma^*\alpha = \lambda\alpha}.
    \]

    By \cite[Corollary 3.3]{MR1896103}, the characteristic polynomial of $\sigma^*:\rH^2(S,\C)\to \rH^2(S,\C)$ can be written as 
    \[
        \chi(t) = f(t)\cdot\phi_1(t)\cdots\phi_m(t)
    \]
    where $f(t)$ is either $1$ or a Salem polynomial and the $\phi_i$'s are cyclotomic polynomials.
    Since $\lambda$ is not a root of unity, it must be a root of $f(t)\ne 1$. Moreover, $\lambda$ must be a simple root, since $f$ is an irreducible polynomial  over $\mathbb Q$. Since $\lambda$ is not a root of unity, it cannot be a root of any cyclotomic polynomial, and we conclude that $\lambda$ has algebraic multiplicity $1$. 
    
    This shows that the $\lambda$-eigenspace of $\sigma^*: \rH^2(S,\C)\to \rH^2(S,\C)$ is spanned by the single eigenvector $[\omega]\in \rH^{2,0}(S)\subseteq \rH^2(S,\C)$.  As a result, there is no $(1,1)$-type $\lambda$-eigenvector, i.e.
    \[
        \rH^1(S,T_S)^\sigma = \set{\alpha\in \rH^{1,1}(S)|\sigma^*\alpha = \lambda\alpha} = 0.\qedhere
    \]
\end{proof}

\section{The Pinching Construction $X(\sigma)$}

In this section, we introduce the pinching construction and discuss some of its basic properties (Cf. \cite{das2026abundancesemilogcanonical}).

\begin{df}
     Let $S$ be a compact complex manifold and let $\sigma$ be an automorphism of $S$. We define a pinched variety
     $X(S,\sigma)$, or simply $X(\sigma)$, as follows: Let $X' = S\times \mathbb P^1$, $D_0 = S\times 0$ and $D_\infty = S\times \infty$. We define $\mu: X'\to X(\sigma)$ as the quotient morphism obtained by identifying $D_0,D_\infty$ via $\sigma$.
\end{df}

We will denote $i_0: D_0 = S\times 0\to X'$ and $i_\infty:D_\infty = S\times\infty\to X'$ as the closed immersions, $p,q$ as the projection morphisms of $X'$ onto $S$ and $\mathbb P^1$ respectively, and put $D := \mu(D_0) = \mu(D_\infty)$.

Since $X(\sigma)$ is reduced and lci, we have $L_{X(\sigma)}^\bullet = \Omega_{X(\sigma)}[0]$.

\begin{lem}\label{conductor}
    We have $\mathscr T_{X(\sigma)}^1 \cong \cO_D$. In particular, $h^0(X(\sigma),\mathscr T_{X(\sigma)}^1) = 1$.
\end{lem}

\begin{proof}
    We will cover $X(\sigma)$ by two open subsets $U,V$ as follows: Let $V = \mu(S\times (\mathbb P^1-\set{0,\infty}))$ and $U = \mu(S\times\dt_0\coprod S\times \dt_\infty)$ where $\dt_0,\dt_\infty$ are small polydisks around $0,\infty$ respectively. Consequently, we have
    \[
        U \cong S\times \set{xy = 0:x,y\in\dt},
    \]
    and
    \[
        V \cong S\times (\mathbb P^1-\set{0,\infty}).
    \]

    On the one hand, since $V$ is nonsingular, we have $\mathscr T^1_{X(\sigma)}|_V = \mathscr Ext^1(\Omega_V,\cO_V) = 0$ because $\Omega_V$ is a vector bundle.

    One the other hand, by Example \ref{hypersurface-deformation}, we compute that 
    \[
        \mathscr T_U^1 = \mathscr Ext^1(\Omega_U,\cO_U) = \cO_U/(x,y) = \cO_D.
    \]
    Since $\mathscr T_U^1$ is supported on $D$, it agrees with $\mathscr T_V^1$ on the overlap $U\cap V$. We conclude that $\mathscr T_{X(\sigma)}^1 \cong \cO_D$ as desired.
\end{proof}

\begin{lem}\label{equivariant-cohomology}
    Let $S$ be a compact complex manifold with $\rH^0(S,T_S) = 0$ and $\rH^1(S,\cO_S) = 0$ and let $\sigma$ be an automorphism of $S$. Then, $\rH^1(X(\sigma),T_{X(\sigma)}) \cong \rH^1(S,T_S)^\sigma$.
\end{lem}

\begin{remark}
    Note that $\rT_0\op{Def}(S,\sigma) = \rH^1(S,T_S)^\sigma$. Intuitively, this lemma tells us that locally trivial 1st order deformations of $X(\sigma)$ come from equivariant deformations of $(S,\sigma)$.
\end{remark}

\begin{proof}
    We adapt the calculations in \cite{fantechi2021deformationssemismoothvarieties} to our case.  We first describe $X'\to X(\sigma)$ by the following Ferrand pushout diagram
    \[
        \begin{tikzcd}
            \bar{Y} = S\coprod S\arrow{d}{\bar j:=i_0\coprod i_\infty}\arrow{r}{g:=id\coprod \sigma} & Y=S\arrow{d}{j} \\
            X' = S\times \mathbb P^1\arrow{r}{\mu} & X(\sigma)
        \end{tikzcd}
    \]
    Our goal is to compute $\rH^1(X(\sigma),T_{X(\sigma)})$ using the short exact sequence \cite[Theorem 1.1(i)]{fantechi2021deformationssemismoothvarieties}. In fact, by \cite[Theorem 1.1(ii)]{fantechi2021deformationssemismoothvarieties}, there is a short exact sequence
    \[
        \ses{(g_*T_{\bar Y})^{inv}}{g_*(T_{X'}|_{\bar Y})}{\mathscr G}.
    \]
    Since $X' = S\times \mathbb P^1$, we have $T_{X'} = p^*T_S\oplus q^*T_{\mathbb P^1}$. This shows that 
    \[
        g_*(T_{X'}|_{\bar Y}) \cong (T_S\oplus \cO_S)\oplus (T_S\oplus \cO_S),
    \]
    where the $T_S$'s come from the tangent bundles of $D_0,D_\infty$ respectively, and $\cO_{S}$'s come from the normal bundles of $D_0,D_\infty$ respectively.
    
    Since $\bar Y$ is a disjoint union of two copies of $S$, the pushforward satisfies $g_*T_{\bar Y} \cong  T_S\oplus T_S$. The involution $\iota$ on $\bar Y$ is the automorphism that switches two components (see \cite[4.1]{fantechi2021deformationssemismoothvarieties}). As a result, the invariant subsheaf is given by
    \[
        (g_*T_{\bar Y})^{inv} = \set{(v,0,v,0)\in (T_S\oplus \cO_S)\oplus (T_S\oplus \cO_S)} \subseteq g_*(T_{X'}|_{\bar Y}),
    \]
    which implies that the quotient sheaf satisfies $\mathscr G\cong T_S\oplus \mathscr O_S^2$. Moreover, from this quotient sheaf construction, the morphism $g_*(T_{X'}|_{\bar Y})\to \mathscr G$ can be described as 
    \[
        (T_S\oplus \cO_S)\oplus (T_S\oplus \cO_S)\to T_S\oplus \mathscr O_S^2,
    \]
    \[
        (v_0,w_0,v_\infty,w_\infty) \mapsto (v_0-v_\infty, w_0,w_\infty).
    \]

    Next, by \cite[Theorem 1.1(i)]{fantechi2021deformationssemismoothvarieties}, there is a short exact sequence
    \[
        \ses{T_{X(\sigma)}}{\mu_*T_{X'}}{j_*\mathscr G},
    \]
    which induces a long exact sequence
    \[
        \rH^0(X',T_{X'})\xrightarrow{\phi}\rH^0(S,\mathscr G)\to \rH^1(X(\sigma),T_{X(\sigma)})\to\rH^1(X',T_{X'})\xrightarrow{\psi}\rH^1(S,\mathscr G). 
    \]
    We claim that $\phi$ is surjective. In fact,  since $\rH^0(S,T_S) = 0$, we have the following calculations
    \[
        \rH^0(S,\mathscr G) \cong \rH^0(S,T_S\oplus \mathscr O_S^2) \cong \rH^0(S,\cO_S)^2,
    \]
    \[
        \rH^0(X',T_{X'}) \cong \rH^0( p^*T_S\oplus q^*T_{\mathbb P^1})\cong \rH^0(\mathbb P^1,T_{\mathbb P^1}).
    \]

    We can then regard  $\phi:\rH^0(\mathbb P^1,\cO(2))\to\C^2$ as the evaluation morphism of $T_{\mathbb P^1}$ at $0,\infty$, which is surjective. 

    Therefore, the long exact sequence reduces to 
    \[  
        0\to \rH^1(X(\sigma),T_{X(\sigma)})\to\rH^1(X',T_{X'})\xrightarrow{\psi}\rH^1(S,\mathscr G).
    \]
    On the one hand, the morphism $\mu_*T_{X'}\to \mathscr G$ is 
    \[
        \mu_*(p^*T_S\oplus q^*T_{\mathbb P^1})\to j_*(T_S\oplus \cO_S^2), 
    \]
    \[
        \ (v,w)\mapsto (v|_{D_0}-\sigma_*v|_{D_\infty},w|_{D_0},(\sigma^*)^{-1}w|_{D_\infty}).
    \]
    
    On the other hand, the K\" unneth formula implies 
        \begin{align*}
            \rH^1(X',T_{X'}) &\cong \rH^1(S\times \mathbb P^1,p^*T_S\oplus q^*T_{\mathbb P^1})\\ 
            & \cong \rH^1(S\times \mathbb P^1,p^*T_S)\oplus \rH^1(S\times \mathbb P^1, q^*T_{\mathbb P^1})\\
            &\cong [\rH^0(T_S)\otimes \rH^1(\cO_{\mathbb P^1})] \oplus [\rH^1(T_S)\otimes \rH^0(\cO_{\mathbb P^1})]\\
            &\quad \oplus [\rH^0(\cO_S)\otimes \rH^1(T_{\mathbb P^1})] \oplus [\rH^1(\cO_S)\otimes \rH^0(T_{\mathbb P^1})] \\
            &\cong \rH^1(S,T_S).
        \end{align*}
    We also have
    \[
        \rH^1(S,\mathscr G) = \rH^1(S, T_S\oplus \mathscr O_S^2) = \rH^1(S,T_S).
    \]
    We conclude that $\psi = 1-\sigma_*: \rH^1(S,T_S)\to \rH^1(S,T_S)$. It follows that $\rH^1(X(\sigma),T_{X(\sigma)}) = \ker(\psi) = \rH^1(S,T_S)^\sigma$.
\end{proof}

\begin{remark}
    In particular, Lemma \ref{equivariant-cohomology} applies when $S$ is a compact K\"ahler manifold with $\omega_S \cong \cO_S$ and $\rH^0(S,T_S) = 0$. In fact, since $\omega_S \cong \cO_S$, by Serre duality, we have
    \[
        \rH^1(S,\cO_S) \cong \rH^{n-1}(S,\cO_S)^\vee.
    \]
    We then calculate that
    \[
        \rH^{n-1}(S,\cO_S)  = \rH^{0,n-1}(S)\cong \rH^{n-1,0}(S) = \rH^0(S,\Omega_S^{n-1}) \cong \rH^0(S,T_S) = 0,
    \]
    where the last isomorphism comes from a contraction pairing.
\end{remark}

When $\omega_S \cong \cO_S$, the pinched variety $X(\sigma)$ is 'minimal' in the following sense:

\begin{lem}\label{canonical-nef}
    The dualizing sheaf $\omega_{X(\sigma)}$ is an (analytically) nef line bundle.
\end{lem}

\begin{proof}
    Since $X(\sigma)$ is  lci, the dualizing sheaf $\omega_{X(\sigma)}$ is a line bundle.  Then, we have the following isomorphisms
    \[
        \mu^*\omega_{X(\sigma)} \cong \omega_{S\times \mathbb P^1}(D_0+D_\infty) \cong \cO_{S\times \mathbb P^1},
    \]
    where $\mu: S\times \mathbb P^1\to X(\sigma)$ is the normalization map. Since $\mu$ is finite and surjective, we conclude that $\omega_{X(\sigma)}$ is nef.
\end{proof}

\section{The Kuranishi Family of $X(\sigma)$}

In this section, we construct the Kuranishi family of $X(\sigma)$. We accomplish this goal by combining the pinching deformation and the universal deformation of $(S,\sigma)$. We also refer to \cite{MR1922107} for the constructions of pinching degenerations  and relevant calculations.

Let $S$ be a compact K\"ahler manifold with $\omega_S\cong \cO_S$ and $\rH^0(S,T_S) = 0$ and let $\sigma$ be an automorphism of $S$. Then, there exists a Kuranishi family
\[
    p:\mathscr S\to \operatorname{Def}(S,\sigma),
\]
such that the fiber over $t\in \Def(S,\sigma)$ is an automorphism pair $(\mathscr S_t,\sigma_t)$.

Let $q:\mathscr E\to \dt$ be the standard degeneration from elliptic curves to a pinched projective line $\mathscr E_0 \cong \mathbb P^1/0\sim\infty$. Let $\tilde{\mathscr E}\to \mathscr E$ be the universal covering of $\mathscr E$.

Since $\pi_1(\mathscr E) = \pi_1(\mathscr E_0) \cong \mathbb Z$, there is a deck transformation action $\mathbb Z\act \tilde{\mathscr E}$. Let $\tau:\tilde{\mathscr E}\to \tilde{\mathscr E}$ be the translation action given by the generator $1\in \Z$. Then, there is a group action
\[
    \Z\act \mathscr S\times \tilde{\mathscr E},\quad 1\cdot (s,e)\mapsto (\sigma_{p(s)}(s),\tau(e)).
\]

Then, we define the following family
\[
    \pi:\mathscr X := \frac{\mathscr S\times \tilde{\mathscr E}}{\Z}\to\Def(S,\sigma)\times \mathscr E\to \Def(S,\sigma)\times \dt.
\]

\begin{lem}\label{kuranishi-family}
    Let $\pi:\mathscr X\to \Def(S,\sigma)\times \dt$ be the family constructed  above. Then, we have
    \begin{enumerate}
        \item $\mathscr X\to \Def(S,\sigma)\times \mathscr E$ is a proper smooth morphism. In particular, $\mathscr X$ is smooth;
        \item $\pi$ is a proper flat family;
        \item $\mathscr X_{(s,0)} \cong X(\sigma_s)$;
        \item For every $s\in \Def(S,\sigma)$ and $t\ne 0$, we have $\mathscr X_{(s,t)}\to \mathscr E_t$ is an $\mathscr S_s$-fiber bundle over an elliptic curve $\mathscr E_t$, and $\mathscr X_{(s,t)}$ is nonsingular.
    \end{enumerate}
\end{lem}

\begin{proof}
    (1) Since the total family $\mathscr E$ is nonsingular, we have $\mathscr S\times\tilde{\mathscr E}$ is nonsingular. Since the group action $\Z\act \mathscr S\times \tilde{\mathscr E}$ is free and properly discontinuous, we have  $\mathscr X = \mathscr S\times\tilde{\mathscr E}/\Z$ is a complex manifold.

    Next, denote $\phi: \tilde{\mathscr E}\to \mathscr E$ and $\psi: \mathscr X\to \Def(S,\sigma)\times \mathscr E$. For each $e\in \mathscr E$, choose a neighborhood $U\subseteq \mathscr E$ that is evenly covered, i.e., $\phi^{-1}(U) = \coprod U_i$. Since the deck  action $\Z\act\tilde{\mathscr E}$ permutes $U_i$ freely, we have 
    \[
        \psi^{-1}(\Def(S,\sigma)\times U) \cong \frac{ \mathscr S\times \coprod_i U_i}{\Z} \cong \mathscr S\times U.
    \]
    It is clear that $\mathscr S\times U\to \Def(S,\sigma)\times U$ is smooth and proper.

    (2) Properness and flatness are stable under composition.

    (3) When $t = 0$, we have $\tilde{\mathscr E}_0$ is but a connected chain of $\mathbb P^1$'s:
    \[
        \tilde{\mathscr E}_0 \cong \frac{\coprod_{i\in \Z} \mathbb P^1}{0_{i}\sim\infty_{i+1}},
    \]
    where $(a,z)_i$ is a point in the $i$-th copy of $\mathscr S\times \mathbb P^1$.

    Under this isomorphism, the $\Z$-action on $\mathscr S_s\times \tilde{\mathscr E}_0$ is given by 
    \[
      1\cdot(a,z)_i\mapsto (\sigma_s(a),z)_{i+1}.
    \]
    As a result, the quotient is given by
    \[
        \frac{\mathscr S_s\times \tilde{\mathscr E}_0}{\Z}  \cong \frac{\mathscr S_s\times \mathbb P^1}{(a,\infty)\sim(\sigma_s(a),0)} \cong X(\sigma_s). 
    \]

    (4) For each $e\in \mathscr E_t$, we choose a small enough neighborhood $U\subseteq \mathscr E$ of $e$. Then, we have
    \[
        \mathscr X_{(s,t)}|_{U\cap \mathscr E_t} \cong \mathscr S_s\times (U\cap \mathscr E_t).
    \]
    It follows that $\mathscr X_{(s,t)}\to \mathscr E_t$ is an $\mathscr S_s$-fiber bundle.
\end{proof}

Near the pinching point of $\mathscr E_0 = \mathbb P^1/0\sim \infty$, the degeneration $q:\mathscr E\to \dt$ takes the form
\[
     U = \set{(u,v,t): uv = t} \to \dt \subseteq  \set{t\in\C},
\]
where $U\subseteq \mathscr E$ is a neighborhood of the pinching point.

Recall that we denoted $p: \mathscr S\to \operatorname{Def}(S,\sigma)$ as the Kuranishi family.
Then, $\pi$ can be explicitly described by
\begin{equation}\label{eq: family-local-chart}
     p\times q|_U:\mathscr S\times U\to \Def(S,\sigma)\times \dt, \quad (x,u,v)\to (p(x),uv).
\end{equation}

We claim that $\pi$ is the Kuranishi family of $X(\sigma)$:

\begin{thm}
    Let $S$ be a compact K\"ahler manifold with $\omega_S\cong \cO_S$ and $\rH^0(S,T_S) = 0$ and $\sigma$ be an automorphism of $S$. Then, $\Def(X(\sigma)) \cong \Def(S,\sigma)\times \dt$ and
  $\pi:\mathscr X\to \Def(S,\sigma)\times \dt$ constructed above is a Kuranishi family of $X(\sigma)$.
\end{thm}

\begin{proof}
    By Theorem \ref{unobstruction}, we know $\Def(S,\sigma)\times \dt$ is smooth. By \cite[3.8]{MR294702}, it suffices to show that the Kodaira-Spencer map
    \[
        \kappa: T_0\Def(S,\sigma)\times \C \frac{d}{dt}\to T_X^1.
    \]
    is an isomorphism.

    By \cite[Theorem 4.1]{MR508121}, there exists a local-to-global exact sequence
    \[
        0\to \rH^1(X(\sigma),T_{X(\sigma)})\xrightarrow{i} T^1_{X(\sigma)}\xrightarrow{\gamma} \rH^0(X(\sigma),\mathscr T_{X(\sigma)}^1).
    \]    
    By Lemma \ref{equivariant-cohomology}, the sequence takes the form
    \[
        0\to  T_0\Def(S,\sigma)\cong \rH^1(S,T_{S})^\sigma\xrightarrow{i} \op{Ext}^1(\Omega_{X(\sigma)},\cO_{X(\sigma)})\xrightarrow{\gamma} \rH^0(D,\cO_D)\cong \C.
    \]
    By \eqref{eq: family-local-chart}, the direction $d/dt$ induces a 1st order deformation
    \[
        S\times \set{uv=\epsilon}\to \dt_\epsilon.
    \]
    By Example \ref{hypersurface-deformation}, we have
    \[
        \gamma\circ \kappa\biggl(\frac{d}{dt}\biggl) = 1 \in \rH^0(D,\cO_D).
    \]
    where $\frac{d}{dt}$ is the unit tangent of $\dt$. This shows that $\gamma$ is surjective.

    Next, given $v\in T_0\Def(S,\sigma) \cong \rH^1(S,T_S)^\sigma$, the 1st order deformation takes the form
    \[
        \mathscr S_{\epsilon v}\times \set{uv = 0}\to \dt_{\epsilon}.
    \]
    By Example \ref{hypersurface-deformation}, we have $\gamma\circ \kappa(v) = 0$ and hence $\kappa(v)\in \ker(\gamma)$. 
    
    By the construction of the  family $\pi$ and the calculations in Lemma \ref{equivariant-cohomology}, we have $i(\kappa_p(v)) = \kappa_\pi(v)$, where $\kappa_p(v)$ is regarded as a class in $\rH^1(S,T_S)^\sigma$ under the isomorphism $T_0\Def(S,\sigma) \cong \rH^1(S,T_S)^\sigma$. We conclude that $\kappa|_{T_0\Def(S,\sigma)}$ is injective
    
    Since 
    \[
        \ker(\gamma) = \rH^1(S,T_S)^\sigma \cong T_0\Def(S,\sigma),
    \]
    we conclude that $\kappa({T_0\Def(S,\sigma)}) = \ker(\gamma)$ by dimension counting. This shows that $\kappa$ is an isomorphism and we are done.
\end{proof}

\begin{proof}[Proof of Theorem \ref{main-A}]
    By \cite[Theorem 4.1]{MR1896103}, there exists a K3 surface  $S$  and an automorphism $\sigma$  of $S$ such that the action of $\sigma$ on $\rH^{2,0}(S)$ has infinite order. By Lemma \ref{canonical-nef}, we have $\omega_{X(\sigma)}$ is nef. By Lemma \ref{rigidity}, we have $\rH^1(S,T_S)^\sigma  =0$ and hence by Theorem \ref{main-B}, the pinching deformation is a Kuranishi family of $X(\sigma)$. By Lemma \ref{kuranishi-family}, for $t\ne 0$, we have $\mathscr X_t$ is isomorphic to an $S$-fiber bundle over an elliptic curve. Since $S$ is K\"ahler and non-algebraic by \cite[Theorem 3.5]{MR1896103}, we know $S$ and hence $\mathscr X_t$ cannot be Moishezon. 
\end{proof}

\bibliographystyle{plainurl}
\bibliography{reference1}

\end{document}